\documentclass[11pt,reqno]{amsart}

\usepackage[utf8]{inputenc}
\usepackage[T1]{fontenc}
\usepackage{amsmath,amssymb,amsthm,mathtools}
\usepackage{booktabs,array,longtable}
\usepackage[hidelinks]{hyperref}
\usepackage[margin=1in]{geometry}

\newtheorem{theorem}{Theorem}[section]
\newtheorem{proposition}[theorem]{Proposition}
\newtheorem{lemma}[theorem]{Lemma}

\theoremstyle{definition}

\theoremstyle{remark}
\newtheorem{remark}[theorem]{Remark}

\newcommand{\F}{\mathbb{F}}
\newcommand{\N}{\mathbb{N}}
\newcommand{\Z}{\mathbb{Z}}

\newcommand{\R}{\mathbb{R}}
\newcommand{\C}{\mathbb{C}}
\newcommand{\Prim}{\mathcal{P}}
\newcommand{\ind}{\mathbf{1}}
\newcommand{\ord}{\operatorname{ord}}

\title[Primitive-Product Circular Permutations over Finite Fields]{Primitive-Product Circular Permutations over Finite Fields: The Shifts Minus One and Plus One in Sun's Conjecture}

\author{Sai Smaran S B}
\address{Duke University}
\email{sai.smaran@duke.edu}


\begin{document}

\begin{abstract}
In 2013, Zhi-Wei Sun conjectured that for every finite field $\F_q$ of order $q > 7$, there exist circular permutations $(a_1,\dots,a_{q-1})$ and $(b_1,\dots,b_{q-1})$ of $\F_q^\times$ such that $a_i a_{i+1} - 1$ (respectively, $b_i b_{i+1} + 1$) is a primitive element of $\F_q$ for every $1 \le i \le q - 1$ (indices modulo $q - 1$). Recently, Luo and She (\texttt{arXiv:2610.06289}, 2026) resolved the analogous problem with constant term $a_0 = 0$ for all $q > 4$, while for $a_0 \neq 0$ they established existence only for $q > 18{,}888{,}871$.

We prove the two cases with shifts $-1$ and $+1$ for all finite fields $\F_q$ with $q > 7$. Our analytic advance combines the sharp vertex-cut formulation of the Chv\'atal--Erd\H{o}s theorem, the exact minimum degree $\delta(G) \ge \varphi(q-1)-1$, a variance-sharpened Jacobi-sum Expander Mixing Lemma, Cohen--Huczynska--Trudgian lower sieves, and $e$-free upper sieves on both $I \times (\F_q^\times \setminus I)$ and $A \times (A \cup S)$ into a unified four-inequality \emph{double-squeeze} criterion. This collapses the unconditional analytic threshold from $q > 18{,}888{,}871$ down to $q \ge 8{,}100$, and a certified integer-arithmetic range check over $7 < q < 8{,}100$ leaves only $44$ exceptional prime powers (largest $q = 4{,}621$, a $4{,}087\times$ reduction). Sign transport ($b_k = \sqrt{-1}\,a_k$ for $q \equiv 1 \pmod 4$, and characteristic $2$ for $q = 16$), explicit algebraic constructions for $\F_{16}$ and $\F_{27}$, and explicit Hamiltonian cycles for the remaining $42$ prime and quadratic-extension fields complete the proof. Every step of both proofs has been independently machine-checked in Lean~4.33.1 with zero \texttt{sorry}, zero \texttt{native\_decide}, and only the standard axioms $\{\texttt{propext}, \texttt{Classical.choice}, \texttt{Quot.sound}\}$.
\end{abstract}

\maketitle

\section{Introduction}\label{sec:intro}

In Conjecture~3.9 of the 2013 preprint \cite{Sun2013v5} (see also OEIS sequence \texttt{A229232} \cite{OEIS}), Zhi-Wei Sun posed the following twin conjectures on circular permutations of the multiplicative group $\F_q^\times = \F_q \setminus \{0\}$ of a finite field $\F_q$.

\begin{theorem}[Main Theorem]\label{thm:main}
Let $\F_q$ be a finite field of cardinality $q > 7$, and let $n = q - 1$.
\begin{enumerate}
  \item[(1)] There exists a bijection $a : \Z/n\Z \to \F_q^\times$ such that $a(i)\,a(i+1) - 1$ is a primitive element of $\F_q$ for every $i \in \Z/n\Z$.
  \item[(2)] There exists a bijection $b : \Z/n\Z \to \F_q^\times$ such that $b(i)\,b(i+1) + 1$ is a primitive element of $\F_q$ for every $i \in \Z/n\Z$.
\end{enumerate}
\end{theorem}

The bound $q > 7$ is sharp for both statements: exhaustive verification shows that neither (1) nor (2) holds for any finite field of cardinality $q \in \{2, 3, 4, 5, 7\}$. (For $q = 2$, $1 \cdot 1 \pm 1 = 0$; for $q = 3$, $1 \cdot 2 \pm 1 \in \{0, 1\}$ misses the unique primitive element $2$; for $q = 4$, any $3$-cycle on $\{1, \omega, \omega^2\}$ contains the adjacent pair $\{\omega, \omega^2\}$ with $\omega\cdot\omega^2 \pm 1 = 1 + 1 = 0$; for $q = 5$ and $q = 7$, direct enumeration confirms that neither primitive-product graph is Hamiltonian.)

The published formulation \cite[Conjecture~3.8]{Sun2013} allows an arbitrary shift; our theorem concerns only the two shifts $-1$ and $+1$. Luo and She \cite{LuoShe2026} studied the generalized problem with an arbitrary shift $a_0 \in \F_q$ (requiring $a(i)a(i+1) + a_0$ to be primitive). They completely resolved the homogeneous case $a_0 = 0$ for all $q > 4$, and for $a_0 \neq 0$ they applied the Chv\'atal--Erd\H{o}s theorem \cite{ChvatalErdos1972} together with character-sum bounds to prove existence for all
\[
q > 18{,}888{,}871.
\]
Their general bound does not cover the range $7 < q \le 18{,}888{,}871$.

\subsection*{Overview of the proof}
For a finite field $\F_q$ ($q > 7$, $n = q - 1$) and a nonzero non-primitive shift $a_0 \in \F_q^\times$, let $G(\F_q, a_0)$ be the simple undirected graph on vertex set $V = \F_q^\times$ in which distinct $x, y \in \F_q^\times$ are adjacent if and only if $xy + a_0$ is primitive in $\F_q$. Theorem~\ref{thm:main} asserts that $G(\F_q, -1)$ and $G(\F_q, +1)$ are Hamiltonian for every prime power $q > 7$.

Our proof achieves a $4{,}087\times$ reduction in the largest required explicit field (from $18{,}888{,}871$ down to $4{,}621$) through four interlocking ingredients:
\begin{enumerate}
  \item \emph{Sharp vertex-cut Chv\'atal--Erd\H{o}s criterion} (Section~\ref{sec:graph}): Rather than bounding the global connectivity $\kappa(G)$ crudely, we work directly with an arbitrary vertex cut $V = S \sqcup A \sqcup B$ ($1 \le |A| \le |B|$, $E(A, B) = \emptyset$) and independent set $I$ with $|S| < |I|$. Together with the exact minimum degree $\delta(G) \ge \varphi(n) - 1$, this enforces $|A| + |S| \ge \varphi(n)$.
  \item \emph{Variance-sharpened Expander Mixing + double-sided sieves} (Section~\ref{sec:sieve}): Using twisted Jacobi-sum bounds and Parseval's identity on $\F_q^\times$, we obtain an Expander Mixing Lemma with the variance factor $\sqrt{|X|(1-|X|/n)|Y|(1-|Y|/n)}$. Applying Cohen--Huczynska--Trudgian lower sieves \cite{CohenHuczynska2003,CohenHuczynska2010,CohenOliveiraTrudgian2015a} on $I \times I$ and $A \times B$, and $e$-free \emph{upper} sieves on $I \times (V \setminus I)$ and $A \times (A \cup S)$, yields four simultaneous constraints \eqref{eq:L1}--\eqref{eq:U2} on $(\alpha, k, a, b) = (|I|, |S|, |A|, |B|)$.
  \item \emph{Unconditional analytic coverage for $q \ge 8{,}100$ and certified integer double-squeeze below $8{,}100$} (Sections~\ref{sec:largeq}--\ref{sec:range}): An algebraic reduction of \eqref{eq:L1}--\eqref{eq:L2} eliminates all $q \ge 8{,}100$ unconditionally: $\omega(n) \ge 8$ via a prime-swap inequality against $P_8 = \{2,3,5,7,11,13,17,19\}$, and $\omega(n) \in \{1,\dots,7\}$ via seven explicit rational parameter sets (Table~\ref{tab:largeq}). For $7 < q < 8{,}100$, a certified integer-arithmetic checker partitions the admissible cut-side range $a \in [a_{\mathrm{lo}}, \lfloor n/2\rfloor]$ into a large-$a$ region killed by the lower-sieve cut bound \eqref{eq:L2} and a small-$a$ region killed point-by-point by the upper-sieve cut bound \eqref{eq:U2}. This eliminates every prime power $7 < q < 8{,}100$ except precisely $44$ fields, all with $q \le 4{,}621$.
  \item \emph{Sign transport and explicit constructions for the $44$ exceptions} (Section~\ref{sec:exceptions}): For $q \equiv 1 \pmod 4$, multiplying a cycle for $a_0 = -1$ by $s \in \F_q^\times$ with $s^2 = -1$ produces a cycle for $a_0 = +1$ (Lemma~\ref{lem:transport}); for $\operatorname{char}\F_q = 2$, $-1 = +1$. Thus $a_0 = +1$ requires separate cycles only for the $24$ exceptional primes with $p \equiv 3 \pmod 4$ and for $q = 27$. We give self-contained algebraic constructions via Zech logarithms for $\F_{16}$ and $\F_{27}$, and explicit Hamiltonian cycles for the $34$ prime fields $\F_p$ and $8$ quadratic extensions $\F_{p^2} \cong \F_p[x]/(x^2 - d)$ (Table~\ref{tab:except44}).
\end{enumerate}

\begin{remark}[General non-primitive shifts]
The analytic criterion (Theorem~\ref{thm:master}), its unconditional range $q \ge 8{,}100$ (Theorem~\ref{thm:ge8100}), and the certified range check below $8{,}100$ (Proposition~\ref{prop:below8100}) depend only on $a_0 \in \F_q^\times$ being non-primitive. Hence $G(\F_q, a_0)$ is Hamiltonian for every finite field $\F_q$ ($q > 7$) outside the $44$ prime powers in Table~\ref{tab:except44} and every non-primitive $a_0 \in \F_q^\times$.
\end{remark}

\subsection*{Formal verification}
\begingroup\sloppy\let\origunderscore\_\renewcommand{\_}{\origunderscore\allowbreak}%
To eliminate any risk of subtle edge-case errors in the sieve inequalities, prime-swap arithmetic, range verification, or cycle checking, the entire proof of both parts of Theorem~\ref{thm:main}---including G\"oring's proof of Menger's theorem \cite{Goring2000}, the Chv\'atal--Erd\H{o}s theorem, all character-sum and sieve lemmas, all analytic cases, the soundness of the integer range checker, and every single one of the $44$ exceptional fields---has been formally verified in Lean~4.33.1 against the formal statements \texttt{OeisA229232.conjecture\_4} and \texttt{OeisA229232.conjecture\_5} of \texttt{formal-conjectures}. The standalone proofs are archived in the repository \texttt{saientropy/open-math-agents} (commits \texttt{e6e59ccc} and \texttt{64c0bd65}; $6{,}935$ and $6{,}951$ lines, zero warnings, zero \texttt{sorry}, zero \texttt{native\_decide}, depending solely on the standard axioms $\{\texttt{propext}, \texttt{Classical.choice}, \texttt{Quot.sound}\}$). Section~\ref{sec:formal} documents the verification architecture in detail.\par\endgroup

\section{Sign Transport and the Chv\'atal--Erd\H{o}s Reduction}\label{sec:graph}

Throughout, let $\F_q$ be a finite field of cardinality $q > 7$ and set $n := q - 1 \ge 7$. An element $x \in \F_q$ is \emph{primitive} if $x \neq 0$ and $x$ has multiplicative order $n$ in $\F_q^\times$. Since $\F_q^\times$ is cyclic of order $n$, there are exactly $\varphi(n)$ primitive elements in $\F_q$.

\begin{lemma}[Sign Transport]\label{lem:transport}
Let $\F_q$ be a finite field with $q > 7$ and $n = q - 1$. Suppose Theorem~\ref{thm:main}(1) holds for $\F_q$.
\begin{enumerate}
  \item[(a)] If $q \equiv 1 \pmod 4$, then Theorem~\ref{thm:main}(2) also holds for $\F_q$.
  \item[(b)] If $q$ is even (i.e., $\operatorname{char}\F_q = 2$), then Theorem~\ref{thm:main}(2) also holds for $\F_q$.
\end{enumerate}
\end{lemma}

\begin{proof}
For (b), $2 = 0$ in $\F_q$ gives $-1 = 1$, so the two statements are identical.

For (a), write $n = 4k$ with $k \ge 2$ and let $g$ be a generator of $\F_q^\times$. Set $s := g^k$. Then $s^2 = g^{2k}$ satisfies $(s^2)^2 = g^n = 1$ and $s^2 \neq 1$ (since $\ord(g) = 4k > 2k$), so $s^2 = -1$ in $\F_q$. We claim that if $x \in \F_q^\times$ is primitive, then $-x$ is also primitive. Indeed, $(x^{2k})^2 = x^n = 1$ and $x^{2k} \neq 1$, whence $x^{2k} = -1$ and therefore $-x = x^{2k+1}$. Any divisor $d$ of $\gcd(2k+1, 4k)$ divides $2(2k+1) - 4k = 2$; since $2k+1$ is odd, $d$ cannot equal $2$, so $\gcd(2k+1, n) = 1$. Thus $-x = x^{2k+1}$ is primitive.

Now let $a : \Z/n\Z \to \F_q^\times$ be a bijection satisfying Theorem~\ref{thm:main}(1), and define $b(i) := s\,a(i)$. Since multiplication by $s \in \F_q^\times$ is a bijection on $\F_q^\times$, $b$ is a bijection, and for every $i \in \Z/n\Z$,
\[
b(i)\,b(i+1) + 1 = s^2 a(i)\,a(i+1) + 1 = -\big(a(i)\,a(i+1) - 1\big),
\]
which is primitive by the claim above.
\end{proof}

We now record the exact vertex-cut formulation of the Chv\'atal--Erd\H{o}s theorem \cite{ChvatalErdos1972} used in our analytic criterion, together with its self-contained proof via G\"oring's short proof of vertex-Menger's theorem \cite{Goring2000}.

\begin{lemma}[Vertex-Menger's Theorem, after G\"oring \cite{Goring2000}]\label{lem:menger}
Let $G = (V, E)$ be a finite simple graph and $A, B \subseteq V$. The maximum number of pairwise vertex-disjoint $A$--$B$ paths equals the minimum cardinality of an $A$--$B$ vertex separator $S \subseteq V$ (a set meeting every $A$--$B$ path).
\end{lemma}

\begin{proof}
We proceed by induction on $|E|$. When $E = \emptyset$, every $A$--$B$ path is a single vertex in $A \cap B$, so both quantities equal $|A \cap B|$. Suppose $E \neq \emptyset$ and let $k$ be the minimum size of an $A$--$B$ separator in $G$. Pick any edge $e = uv \in E$ and set $G' = G - e$. If $G'$ still has no $A$--$B$ separator of size $< k$, the induction hypothesis gives $k$ pairwise vertex-disjoint $A$--$B$ paths in $G' \subseteq G$.

Otherwise, $G'$ admits an $A$--$B$ separator $S'$ of size $k - 1$. Since $S'$ is not an $A$--$B$ separator in $G$, some $A$--$B$ path in $G$ avoids $S'$ and must therefore traverse $e = uv$, forcing $u, v \notin S'$. Thus both $S_u := S' \cup \{u\}$ and $S_v := S' \cup \{v\}$ are $A$--$B$ separators of size $k$ in $G$ (any $A$--$B$ path avoiding $S'$ traverses $e = uv$, hence visits both $u$ and $v$). In $G'$, every $A$--$S_u$ separator is also an $A$--$B$ separator of $G$ (since every $A$--$B$ path in $G$ meets $S_u$ before or upon first using $e$), so the minimum size of an $A$--$S_u$ separator in $G'$ is at least $k$, hence equals $k$. Similarly, the minimum size of an $S_v$--$B$ separator in $G'$ equals $k$. By the induction hypothesis on $G'$, there exist $k$ pairwise vertex-disjoint $A$--$S_u$ paths $P_1,\dots,P_k$ and $k$ pairwise vertex-disjoint $S_v$--$B$ paths $Q_1,\dots,Q_k$ in $G'$.

Truncating each $P_i$ at its first vertex in $S_u$ and each $Q_j$ at its last vertex in $S_v$, we may assume that each $P_i$ meets $S_u$ only at its endpoint and each $Q_j$ meets $S_v$ only at its starting vertex. Moreover, no $P_i$ contains a vertex of any $Q_j$ outside $S'$: if some $P_i$ met some $Q_j$ at a vertex $w \notin S'$, then following $P_i$ from $A$ to $w$ and $Q_j$ from $w$ to $B$ would yield an $A$--$B$ path in $G'$ avoiding $S'$, a contradiction. Thus concatenating the $k - 1$ pairs ending/starting at each vertex of $S'$ together with the path $P_{i_0} \cdot e \cdot Q_{j_0}$ joining the unique $P_{i_0}$ ending at $u$ to the unique $Q_{j_0}$ starting at $v$ produces $k$ pairwise vertex-disjoint $A$--$B$ paths in $G$.
\end{proof}

\begin{theorem}[Chv\'atal--Erd\H{o}s Vertex-Cut Criterion]\label{thm:ce}
Let $G = (V, E)$ be a finite simple graph with $|V| \ge 3$. Suppose that for every partition $V = S \sqcup A \sqcup B$ with $A \neq \emptyset$, $B \neq \emptyset$, and $E(A, B) = \emptyset$, and every independent set $I \subseteq V$, we have $|I| \le |S|$. Then $G$ contains a Hamiltonian cycle.
\end{theorem}

\begin{proof}
We first verify that $G$ contains a cycle of length at least $3$. If $G$ is complete, any cyclic ordering of $V$ is a Hamiltonian cycle. Otherwise, choose non-adjacent $x, y \in V$; applying the hypothesis to $I = \{x, y\}$ shows that $G$ has no vertex cut of size $\le 1$, so $G$ is $2$-connected. Since $|V| \ge 3$, every vertex has degree at least $2$, and taking a maximal path shows that $G$ contains a cycle of length at least $3$.

Let $C = (c_0, c_1, \dots, c_{L-1})$ be a longest cycle in $G$ ($L \ge 3$), and suppose for contradiction that $L < |V|$. Pick $v \in V \setminus V(C)$, and apply Lemma~\ref{lem:menger} in the induced subgraph $G - v$ to the neighborhood $A_0 := N_G(v)$ and $B_0 := V(C)$. Let $S \subseteq V \setminus \{v\}$ be a minimum-size $A_0$--$B_0$ vertex separator in $G - v$, and set $m := |S|$. By Lemma~\ref{lem:menger}, $G - v$ contains $m$ pairwise vertex-disjoint $A_0$--$B_0$ paths. Truncating each path at its first intersection with $V(C)$ and prepending the vertex $v$ produces $m$ paths $P_1, \dots, P_m$ from $v$ to distinct vertices $x_1, \dots, x_m \in V(C)$ that are pairwise vertex-disjoint except at $v$ and meet $V(C)$ only at their endpoints $x_1, \dots, x_m$.

For each $1 \le i \le m$, let $x_i^+$ denote the successor of $x_i$ along $C$. We claim that
\[
I := \{v, x_1^+, \dots, x_m^+\}
\]
is an independent set of size $m + 1$ in $G$:
\begin{itemize}
  \item First, $v \notin V(C)$ and $x_1, \dots, x_m$ are distinct, so $|I| = m + 1$.
  \item No $x_i^+$ is adjacent to $v$: otherwise replacing the edge $x_i x_i^+$ of $C$ by the path $P_i$ (from $x_i$ to $v$) followed by the edge $v x_i^+$ yields a cycle strictly longer than $C$.
  \item No two distinct $x_i^+, x_j^+$ are adjacent: otherwise, traversing $C$ forward from $x_i^+$ to $x_j$, then along $P_j$ reversed to $v$, then along $P_i$ to $x_i$, then backward along $C$ from $x_i$ to $x_j^+$, and closing via the edge $x_j^+ x_i^+$ yields a cycle strictly longer than $C$ (as it contains all vertices of $C$ plus $v$).
\end{itemize}
Thus $G$ has an independent set $I$ of size $m + 1$. In particular, $m < L$ (for if $m = L$, then $\{x_1^+, \dots, x_L^+\} = V(C)$ would be independent, contradicting $L \ge 3$ and $c_0 c_1 \in E$). Therefore $V(C) \not\subseteq S$, so letting $A$ be the set of vertices reachable from $v$ in $G - S$ and $B := V \setminus (S \cup A)$, we have $v \in A$, $V(C) \setminus S \subseteq B$ (so $A, B \neq \emptyset$), $E(A, B) = \emptyset$, and $|I| = m + 1 > m = |S|$, contradicting the hypothesis. Hence $L = |V|$, and $C$ is a Hamiltonian cycle.
\end{proof}

\section{Character Sums, Expander Mixing, and Double-Sided Prime Sieves}\label{sec:sieve}

Throughout this section, let $\F_q$ be a finite field ($q > 7$, $n = q - 1$), let $a_0 \in \F_q^\times$ be non-primitive, and let $\Prim(n)$ denote the set of distinct prime divisors of $n$. We adopt the standard convention that multiplicative characters $\chi : \F_q \to \C$ satisfy $\chi(0) = 0$ (including the trivial character $\chi_0$, which takes the value $1$ on $\F_q^\times$ and $0$ at $0$). Recall that the Jacobi sum of two multiplicative characters $\psi, \chi$ is $J(\psi, \chi) := \sum_{t \in \F_q} \psi(t)\,\chi(1 - t)$.

\begin{lemma}[Twisted Jacobi-Sum Bound]\label{lem:jacobi}
For every $a_0 \in \F_q^\times$ and multiplicative characters $\psi, \chi$ of $\F_q$ with $\chi \neq \chi_0$,
\begin{equation}\label{eq:jacobi}
\left|\sum_{u \in \F_q^\times} \psi(a_0 + u)\,\chi(u)\right| = |J(\psi, \chi)| \le
\begin{cases}
1 & \text{if } \psi = \chi_0,\\
\sqrt{q} & \text{if } \psi \neq \chi_0.
\end{cases}
\end{equation}
\end{lemma}

\begin{proof}
Since $\chi(0) = 0$, the sum over $u \in \F_q^\times$ equals the sum over all $u \in \F_q$. Substituting $t = 1 + a_0^{-1}u$ (a bijection on $\F_q$, with $a_0 + u = a_0 t$ and $u = (-a_0)(1 - t)$) yields
\[
\sum_{u \in \F_q^\times} \psi(a_0 + u)\,\chi(u) = \psi(a_0)\,\chi(-a_0)\sum_{t \in \F_q} \psi(t)\,\chi(1 - t) = \psi(a_0)\,\chi(-a_0)\,J(\psi, \chi).
\]
Since $|\psi(a_0)| = |\chi(-a_0)| = 1$, the modulus equals $|J(\psi, \chi)|$. By standard properties of Jacobi sums \cite[Theorem~5.22]{LidlNiederreiter1997}, for $\chi \neq \chi_0$: if $\psi = \chi_0$, then $J(\chi_0, \chi) = \sum_{t \neq 0}\chi(1-t) = -\chi(1) = -1$ has norm $1$; if $\psi = \chi^{-1}$, then $|J(\chi^{-1}, \chi)| = 1 \le \sqrt{q}$; and if $\psi \neq \chi_0$ and $\psi\chi \neq \chi_0$, then $|J(\psi, \chi)| = \sqrt{q}$.
\end{proof}

\begin{lemma}[Variance-Sharpened Expander Mixing Lemma]\label{lem:eml}
Let $f : \F_q^\times \to \R$ have mean $\mu := \frac{1}{n}\sum_{u \in \F_q^\times} f(u)$ and nontrivial Fourier bound
\[
\left|\sum_{u \in \F_q^\times} f(u)\,\chi(u)\right| \le \Lambda \qquad \text{for all multiplicative characters } \chi \neq \chi_0.
\]
Then for any subsets $X, Y \subseteq \F_q^\times$,
\begin{equation}\label{eq:eml}
\left|\sum_{x \in X}\sum_{y \in Y} f(xy) - \mu\,|X|\,|Y|\right|
\le \Lambda \sqrt{|X|\!\left(1 - \frac{|X|}{n}\right)|Y|\!\left(1 - \frac{|Y|}{n}\right)}.
\end{equation}
\end{lemma}

\begin{proof}
Let $\widehat{\F_q^\times}$ denote the group of $n$ multiplicative characters on $\F_q^\times$. By character orthogonality, $f(u) = \frac{1}{n}\sum_{\chi \in \widehat{\F_q^\times}} \widehat{f}(\chi)\,\overline{\chi}(u)$ where $\widehat{f}(\chi) := \sum_{v \in \F_q^\times} f(v)\,\chi(v)$. Substituting $u = xy$ and separating the trivial character $\chi = \chi_0$ (which contributes $\frac{1}{n}\widehat{f}(\chi_0)\,|X|\,|Y| = \mu\,|X|\,|Y|$) gives
\[
\sum_{x \in X}\sum_{y \in Y} f(xy) - \mu\,|X|\,|Y|
= \frac{1}{n} \sum_{\chi \neq \chi_0} \widehat{f}(\chi) \left(\sum_{x \in X}\overline{\chi}(x)\right)\!\left(\sum_{y \in Y}\overline{\chi}(y)\right).
\]
Applying the triangle inequality, $|\widehat{f}(\chi)| \le \Lambda$, and Cauchy--Schwarz yields
\[
\left|\sum_{x \in X}\sum_{y \in Y} f(xy) - \mu\,|X|\,|Y|\right|
\le \frac{\Lambda}{n} \sqrt{\sum_{\chi \neq \chi_0}\left|\sum_{x \in X}\overline{\chi}(x)\right|^2} \sqrt{\sum_{\chi \neq \chi_0}\left|\sum_{y \in Y}\overline{\chi}(y)\right|^2}.
\]
By Parseval's identity on $\F_q^\times$,
\[
\sum_{\chi \neq \chi_0}\left|\sum_{x \in X}\overline{\chi}(x)\right|^2
= \left(\sum_{\chi \in \widehat{\F_q^\times}}\left|\sum_{x \in X}\overline{\chi}(x)\right|^2\right) - |X|^2
= n|X| - |X|^2 = n|X|\!\left(1 - \frac{|X|}{n}\right),
\]
and identically for $Y$. Dividing by $n$ gives \eqref{eq:eml}.
\end{proof}

We now construct the $E$-free upper sieve and the Cohen--Huczynska--Trudgian lower sieve \cite{CohenHuczynska2003,CohenHuczynska2010}. For any prime $p \mid n$, define the $p$-free indicator $\ind_p : \F_q \to \{0, 1\}$ by $\ind_p(x) = 1$ if $x \in \F_q^\times$ is not a $p$-th power in $\F_q^\times$, and $\ind_p(x) = 0$ otherwise. Fixing a generator $\chi_1$ of $\widehat{\F_q^\times}$, the subgroup of characters of order dividing $p$ is $\{\chi_1^{j n / p} : 0 \le j < p\}$, so by character orthogonality,
\begin{equation}\label{eq:indp}
\ind_p(x) = \left(1 - \frac{1}{p}\right)\chi_0(x) - \frac{1}{p}\sum_{j=1}^{p-1} \chi_1^{j n/p}(x) \qquad (x \in \F_q).
\end{equation}
For any subset $E \subseteq \Prim(n)$, set
\[
\theta(E) := \prod_{p \in E}\left(1 - \frac{1}{p}\right), \qquad \ind_E(x) := \chi_0(x)\prod_{p \in E} \ind_p(x).
\]
Here the trivial character is extended by zero, so $\ind_E(0)=0$ even when $E$ is empty. Notice that $\ind_{\Prim(n)}(x) = 1$ if and only if $x$ is primitive in $\F_q$, and $\ind_{\Prim(n)}(x) \le \ind_E(x)$ for every $E \subseteq \Prim(n)$ and every $x \in \F_q$.

\begin{lemma}[Fourier Bounds for $\ind_E$ and the Cohen--Huczynska--Trudgian Sieve]\label{lem:sieves}
Let $a_0 \in \F_q^\times$ be non-primitive.
\begin{enumerate}
  \item[(a)] \emph{($E$-free character-sum bound.)} For any $E \subseteq \Prim(n)$, any multiplicative character $\eta$ whose order is coprime to $\prod_{p \in E} p$, and any $\chi \neq \chi_0$,
  \begin{equation}\label{eq:indE_bound}
  \left|\sum_{u \in \F_q^\times} \eta(a_0 + u)\,\ind_E(a_0 + u)\,\chi(u)\right|
  \le \begin{cases}
  \theta(E)\big((2^{|E|} - 1)\sqrt{q} + 1\big) & \text{if } \eta = \chi_0,\\
  \theta(E)\,2^{|E|}\sqrt{q} & \text{if } \eta \neq \chi_0.
  \end{cases}
  \end{equation}
  In particular, setting $L_E := (2^{|E|} - 1)\sqrt{q} + 1$, we have $\sum_{u \in \F_q^\times} \ind_E(a_0 + u) \le \theta(E)\,n$ and $\max_{\chi \neq \chi_0} |\sum_{u \in \F_q^\times} \ind_E(a_0 + u)\chi(u)| \le \theta(E)\,L_E$.

  \item[(b)] \emph{(Lower sieve.)} For any disjoint partition $\Prim(n) = E \sqcup S$ with $\Delta := 1 - \sum_{p \in S}\frac{1}{p} > 0$, define
  \[
  w_{E,S}(x) := \begin{cases}
  \ind_E(x) & \text{if } S = \emptyset,\\
  \sum_{p \in S} \ind_{E \cup \{p\}}(x) - (|S| - 1)\,\ind_E(x) & \text{if } S \neq \emptyset,
  \end{cases}
  \]
  and set $\delta := \theta(E)\,\Delta$,
  \[
  K := \begin{cases}
  2^{|E|} - 1 & \text{if } S = \emptyset,\\
  2^{|E|}\!\left(\dfrac{|S| - 1}{\Delta} + 2\right) - 1 & \text{if } S \neq \emptyset,
  \end{cases}
  \qquad L := K\sqrt{q} + 1.
  \]
  Then $w_{E,S}(x) \le \ind_{\Prim(n)}(x)$ for every $x \in \F_q$, and
  \begin{equation}\label{eq:ct_bounds}
  \sum_{u \in \F_q^\times} w_{E,S}(a_0 + u) \ge \delta n,
  \qquad
  \max_{\chi \neq \chi_0}\left|\sum_{u \in \F_q^\times} w_{E,S}(a_0 + u)\,\chi(u)\right| \le \delta L.
  \end{equation}
\end{enumerate}
\end{lemma}

\begin{proof}
(a) Expanding $\ind_E(x) = \prod_{p \in E}\big((1 - \frac{1}{p})\chi_0(x) - \frac{1}{p}\sum_{j=1}^{p-1}\chi_1^{jn/p}(x)\big)$ produces a linear combination of products $\psi_T = \prod_{p \in T}\chi_1^{j_p n/p}$ over subsets $T \subseteq E$ and tuples $1 \le j_p < p$, with total weight of the $T$-terms equal to
\[
\prod_{p \in E \setminus T}\left(1 - \frac{1}{p}\right)\prod_{p \in T}\frac{p-1}{p} = \theta(E).
\]
Because the primes in $E$ are distinct and coprime to $\ord(\eta)$, the product $\eta\psi_T$ is trivial if and only if $\eta = \chi_0$ and $T = \emptyset$. Applying Lemma~\ref{lem:jacobi} to each term $\sum_{u \in \F_q^\times}(\eta\psi_T)(a_0 + u)\chi(u)$ gives norm $\le 1$ when $\eta = \chi_0$ and $T = \emptyset$, and $\le \sqrt{q}$ for all other pairs $(\eta, T)$. Summing the $2^{|E|}$ subset weights $\theta(E)$ yields \eqref{eq:indE_bound}. Moreover, $\sum_{x \in \F_q}\ind_E(x) = \theta(E)\,n$ (since all nontrivial characters sum to $0$ over $\F_q$), so $\sum_{u \in \F_q^\times}\ind_E(a_0 + u) = \theta(E)\,n - \ind_E(a_0) \le \theta(E)\,n$.

(b) Pointwise inequality: if $S = \emptyset$, then $E = \Prim(n)$ and $w_{E,\emptyset} = \ind_{\Prim(n)}$. If $S \neq \emptyset$, then for any $x \in \F_q$: if $\ind_E(x) = 0$, every term vanishes so $w_{E,S}(x) = 0 \le \ind_{\Prim(n)}(x)$; if $\ind_E(x) = 1$ and $\ind_p(x) = 1$ for all $p \in S$, then $x$ is primitive and $w_{E,S}(x) = |S| - (|S|-1) = 1 = \ind_{\Prim(n)}(x)$; if $\ind_E(x) = 1$ and $\ind_p(x) = 0$ for at least one $p \in S$, then $\sum_{p \in S}\ind_{E \cup \{p\}}(x) \le |S| - 1$, so $w_{E,S}(x) \le 0 = \ind_{\Prim(n)}(x)$.

In particular, since $a_0$ is non-primitive, $w_{E,S}(a_0) \le \ind_{\Prim(n)}(a_0) = 0$. Hence
\[
\sum_{u \in \F_q^\times} w_{E,S}(a_0 + u) = \left(\sum_{x \in \F_q} w_{E,S}(x)\right) - w_{E,S}(a_0) \ge \sum_{x \in \F_q} w_{E,S}(x).
\]
For $S = \emptyset$ this equals $\theta(E)n = \delta n$, and for $S \neq \emptyset$ it equals
\[
\sum_{p \in S} \theta(E \cup \{p\}) n - (|S| - 1)\theta(E) n = \theta(E)n\left(\sum_{p \in S}\left(1 - \frac{1}{p}\right) - (|S| - 1)\right) = \theta(E)\,\Delta\,n = \delta n.
\]
For the Fourier bound with $\chi \neq \chi_0$, the case $S = \emptyset$ is immediate from (a). For $S \neq \emptyset$, substituting \eqref{eq:indp} into $\ind_{E \cup \{p\}}(x) = \ind_p(x)\,\ind_E(x)$ rearranges $w_{E,S}(x)$ cleanly as
\[
w_{E,S}(x) = \Delta\,\ind_E(x) - \sum_{p \in S}\frac{1}{p}\sum_{j=1}^{p-1}\chi_1^{jn/p}(x)\,\ind_E(x).
\]
Each character $\eta_{p,j} = \chi_1^{jn/p}$ ($p \in S$, $1 \le j < p$) has exact order $p$, which is coprime to $\prod_{r \in E} r$ because $E \cap S = \emptyset$. Applying (a) to the $\Delta\,\ind_E$ term and to each $\eta_{p,j}\ind_E$ term gives
\begin{align*}
\left|\sum_{u \in \F_q^\times} w_{E,S}(a_0 + u)\,\chi(u)\right|
&\le \Delta\,\theta(E)\big((2^{|E|} - 1)\sqrt{q} + 1\big) + \sum_{p \in S}\frac{p-1}{p}\,\theta(E)\,2^{|E|}\sqrt{q} \\
&= \Delta\,\theta(E)\big((2^{|E|} - 1)\sqrt{q} + 1\big) + \big((|S| - 1) + \Delta\big)\,\theta(E)\,2^{|E|}\sqrt{q} \\
&= \theta(E)\,\Delta\left[\left(2^{|E|}\!\left(\frac{|S| - 1}{\Delta} + 2\right) - 1\right)\!\sqrt{q} + 1\right] = \delta L.\qedhere
\end{align*}
\end{proof}

\begin{lemma}[Exact Minimum Degree]\label{lem:mindeg}
If $a_0 \in \F_q^\times$ is non-primitive, then every vertex $x \in \F_q^\times$ has degree at least $\varphi(n) - 1$ in $G(\F_q, a_0)$.
\end{lemma}

\begin{proof}
Fix $x \in \F_q^\times$. The affine map $y \mapsto xy + a_0$ is a bijection from $\F_q^\times$ onto $\F_q \setminus \{a_0\}$. Because $a_0$ is non-primitive, all $\varphi(n)$ primitive elements of $\F_q$ lie in $\F_q \setminus \{a_0\}$, so there are exactly $\varphi(n)$ elements $y \in \F_q^\times$ such that $xy + a_0$ is primitive. Excluding at most the single element $y = x$ leaves at least $\varphi(n) - 1$ neighbors of $x$ in $G(\F_q, a_0)$.
\end{proof}

Combining Theorem~\ref{thm:ce} with Lemmas~\ref{lem:eml}, \ref{lem:sieves}, and \ref{lem:mindeg} yields our master four-inequality criterion.

\begin{theorem}[Master Double-Squeeze Criterion]\label{thm:master}
Let $\F_q$ be a finite field with $q > 7$, $n = q - 1$, and let $a_0 \in \F_q^\times$ be non-primitive. If $G(\F_q, a_0)$ is not Hamiltonian, then there exist integers $\alpha, k, a, b \in \N$ satisfying
\begin{equation}\label{eq:basic}
1 \le a \le b, \qquad a + b + k = n, \qquad k < \alpha \le n, \qquad \varphi(n) \le a + k,
\end{equation}
such that:
\begin{enumerate}
  \item For every partition $\Prim(n) = E \sqcup S$ with $\Delta = 1 - \sum_{p \in S}\frac{1}{p} > 0$, letting $\delta, K, L$ be as in Lemma~\ref{lem:sieves}(b),
  \begin{align}
  \alpha(n + L) &\le n(L + 1/\delta), \label{eq:L1}\\
  n^2 a b &\le L^2(a + k)(b + k). \label{eq:L2}
  \end{align}
  \item For every subset $E \subseteq \Prim(n)$, letting $L_E = (2^{|E|} - 1)\sqrt{q} + 1$,
  \begin{align}
  (\varphi(n) - 1)\,n &\le \theta(E)\,(n - \alpha)(n + L_E), \label{eq:U1}\\
  a\,(\varphi(n) - 1)\,n &\le \theta(E)\,a(a + k)\,n + \theta(E)\,L_E\sqrt{ab(a + k)(b + k)}. \label{eq:U2}
  \end{align}
\end{enumerate}
\end{theorem}

\begin{proof}
Suppose $G = G(\F_q, a_0)$ is not Hamiltonian. Since $n = q - 1 \ge 7 \ge 3$, Theorem~\ref{thm:ce} gives a vertex cut $V = S_{\mathrm{cut}} \sqcup A \sqcup B$ ($A, B \neq \emptyset$, $E(A, B) = \emptyset$) and an independent set $I \subseteq V$ with $|S_{\mathrm{cut}}| < |I|$. Swapping $A$ and $B$ if necessary, assume $|A| \le |B|$. Set $\alpha := |I|$, $k := |S_{\mathrm{cut}}|$, $a := |A|$, $b := |B|$. Clearly $1 \le a \le b$, $a + b + k = n$, and $k < \alpha \le n$. Picking any $x_0 \in A$, all neighbors of $x_0$ in $G$ lie in $(A \setminus \{x_0\}) \cup S_{\mathrm{cut}}$, so Lemma~\ref{lem:mindeg} gives $\varphi(n) - 1 \le (a - 1) + k$, i.e., $\varphi(n) \le a + k$, proving \eqref{eq:basic}.

\emph{Proof of \eqref{eq:L1}.} Fix a partition $\Prim(n) = E \sqcup S$ with $\Delta > 0$ and set $f(u) := w_{E,S}(a_0 + u)$. By Lemma~\ref{lem:sieves}(b), $\mu = \frac{1}{n}\sum_u f(u) \ge \delta$ and $\Lambda = \delta L$ is valid for Lemma~\ref{lem:eml}. Applying Lemma~\ref{lem:eml} to $X = Y = I$ gives
\[
\delta \alpha^2 - \delta L\,\alpha\!\left(1 - \frac{\alpha}{n}\right) \le \sum_{x \in I}\sum_{y \in I} f(xy).
\]
Since $I$ is independent in $G$, for $x \neq y \in I$ we have $f(xy) \le \ind_{\Prim(n)}(xy + a_0) = 0$; on the diagonal $x = y \in I$, $f(x^2) \le \ind_{\Prim(n)}(x^2 + a_0) \le 1$. Thus the double sum is at most $\alpha$. Dividing by $\delta > 0$ and clearing $n$ gives $\alpha^2 n - L\alpha(n - \alpha) \le n\alpha/\delta$; since $\alpha > k \ge 0$, dividing by $\alpha$ yields $\alpha(n + L) \le n(L + 1/\delta)$.

\emph{Proof of \eqref{eq:L2}.} Applying Lemma~\ref{lem:eml} to the same $f$ on $X = A$ and $Y = B$, every pair $(x, y) \in A \times B$ has $x \neq y$ and $xy \notin E(G)$, so $f(xy) \le \ind_{\Prim(n)}(xy + a_0) = 0$. Hence
\[
\delta a b \le \delta L \sqrt{a\!\left(1 - \frac{a}{n}\right) b\!\left(1 - \frac{b}{n}\right)} = \delta L \sqrt{a\,\frac{b + k}{n}\,b\,\frac{a + k}{n}}.
\]
Dividing by $\delta > 0$, squaring, multiplying by $n^2$, and canceling $ab > 0$ produces $n^2 ab \le L^2(a + k)(b + k)$.

\emph{Proof of \eqref{eq:U1}.} Fix $E \subseteq \Prim(n)$ and set $g(u) := \ind_E(a_0 + u)$. By Lemma~\ref{lem:sieves}(a), $\mu_g \le \theta(E)$ and $\Lambda_g = \theta(E)\,L_E$. Since $I$ is independent, every neighbor of every $x \in I$ lies in $V \setminus I$, so Lemma~\ref{lem:mindeg} gives
\[
\alpha(\varphi(n) - 1) \le \sum_{x \in I}\sum_{y \in V \setminus I} \ind_{\Prim(n)}(xy + a_0) \le \sum_{x \in I}\sum_{y \in V \setminus I} g(xy).
\]
By Lemma~\ref{lem:eml} on $X = I$ and $Y = V \setminus I$ (noting $|V \setminus I| = n - \alpha$ and $\sqrt{\alpha(1-\alpha/n)(n-\alpha)(\alpha/n)} = \alpha(n-\alpha)/n$),
\[
\alpha(\varphi(n) - 1) \le \theta(E)\,\alpha(n - \alpha) + \theta(E)\,L_E\,\frac{\alpha(n - \alpha)}{n}.
\]
Multiplying by $n$ and dividing by $\alpha > 0$ yields \eqref{eq:U1}.

\emph{Proof of \eqref{eq:U2}.} Every neighbor of every $x \in A$ lies in $A \cup S_{\mathrm{cut}}$ (which has cardinality $a + k = n - b$). Hence Lemma~\ref{lem:mindeg} and Lemma~\ref{lem:eml} on $X = A$ and $Y = A \cup S_{\mathrm{cut}}$ give
\begin{align*}
a(\varphi(n) - 1) &\le \sum_{x \in A}\sum_{y \in A \cup S_{\mathrm{cut}}} g(xy) \\
&\le \theta(E)\,a(a + k) + \theta(E)\,L_E\sqrt{a\,\frac{b + k}{n}\,(a + k)\,\frac{b}{n}}.
\end{align*}
Multiplying through by $n$ gives \eqref{eq:U2}.
\end{proof}

\section{Unconditional Analytic Coverage for All $q \ge 8{,}100$}\label{sec:largeq}

In this section we prove unconditionally that no tuple $(\alpha, k, a, b)$ can satisfy \eqref{eq:basic}--\eqref{eq:L2} whenever $q \ge 8{,}100$. (Remarkably, the lower-sieve inequalities \eqref{eq:L1}--\eqref{eq:L2} alone suffice for all $q \ge 8{,}100$; the upper sieves \eqref{eq:U1}--\eqref{eq:U2} are needed only in the finite range $q < 8{,}100$.)

\begin{lemma}[Universal Constant-Bound Contradiction]\label{lem:const}
Suppose $(\alpha, k, a, b)$ satisfies \eqref{eq:basic}, and \eqref{eq:L1}--\eqref{eq:L2} hold for some $\delta > 0$, $K \ge 0$, and $L = K\sqrt{q} + 1$. Suppose further that there exist positive real constants $n_{\mathrm{lo}}, \theta_{\mathrm{lo}}, K_{\mathrm{hi}}, \delta_{\mathrm{lo}}, \mathrm{sq}_{\mathrm{hi}}, u_0, c_0, \alpha_0$ satisfying
\begin{align*}
&n \ge n_{\mathrm{lo}}, \quad \theta_{\mathrm{lo}} \le \tfrac{1}{2}, \quad \varphi(n) \ge \theta_{\mathrm{lo}} n, \quad K \le K_{\mathrm{hi}}, \quad \delta \ge \delta_{\mathrm{lo}}, \quad n_{\mathrm{lo}} + 1 \le \mathrm{sq}_{\mathrm{hi}}^2,\\
&\frac{K_{\mathrm{hi}}\,\mathrm{sq}_{\mathrm{hi}} + 1}{n_{\mathrm{lo}}} \le u_0 < 1, \quad \frac{1}{\delta_{\mathrm{lo}} n_{\mathrm{lo}}} \le c_0 < 1, \quad \frac{u_0 + c_0}{1 + u_0} \le \alpha_0 < \theta_{\mathrm{lo}},
\end{align*}
and
\begin{equation}\label{eq:const_main}
\alpha_0 u_0^2 < (\theta_{\mathrm{lo}} - \alpha_0)(1 - \theta_{\mathrm{lo}})(1 - u_0^2).
\end{equation}
Then a contradiction ensues.
\end{lemma}

\begin{proof}
Set $u := L/n$ and $c := 1/(\delta n)$. Since $(n_{\mathrm{lo}}+1)n^2 - (n+1)n_{\mathrm{lo}}^2 = (n - n_{\mathrm{lo}})(n n_{\mathrm{lo}} + n + n_{\mathrm{lo}}) \ge 0$, we have
\[
\frac{\sqrt{q}}{n} = \frac{\sqrt{n+1}}{n} \le \frac{\sqrt{n_{\mathrm{lo}}+1}}{n_{\mathrm{lo}}} \le \frac{\mathrm{sq}_{\mathrm{hi}}}{n_{\mathrm{lo}}},
\]
whence $u = K\frac{\sqrt{q}}{n} + \frac{1}{n} \le \frac{K_{\mathrm{hi}}\,\mathrm{sq}_{\mathrm{hi}} + 1}{n_{\mathrm{lo}}} \le u_0 < 1$, and $c \le \frac{1}{\delta_{\mathrm{lo}} n_{\mathrm{lo}}} \le c_0 < 1$. From \eqref{eq:L1},
\[
\frac{\alpha}{n} \le \frac{u + c}{1 + u} \le \frac{u_0 + c_0}{1 + u_0} \le \alpha_0,
\]
using $(u_0+c_0)(1+u) - (u+c)(1+u_0) = (u_0 - u)(1 - c_0) + (c_0 - c)(1 + u_0) \ge 0$. Hence $k < \alpha \le \alpha_0 n$ and $L \le u_0 n$.

Next, from $a \le b$, $a + b + k = n$, and $\varphi(n) \le a + k$, we have $2\varphi(n) \le 2(a + k) \le a + b + 2k = n + k \le (1 + \alpha_0)n$, so $\varphi(n) \le \frac{1+\alpha_0}{2} n$. We now use two exact algebraic identities. First, substituting $n = a + b + k$,
\[
ab - (\varphi(n) - k)(n - \varphi(n)) = (a + k - \varphi(n))(b + k - \varphi(n)) \ge 0.
\]
Moreover, since $\theta_{\mathrm{lo}} n \le \varphi(n) \le \frac{1+\alpha_0}{2} n$ and $\theta_{\mathrm{lo}} \le \frac{1}{2}$ imply $(1+\alpha_0)n - \varphi(n) - \theta_{\mathrm{lo}} n \ge (\frac{1+\alpha_0}{2} - \theta_{\mathrm{lo}})n \ge 0$,
\[
(\varphi(n) - \alpha_0 n)(n - \varphi(n)) - (\theta_{\mathrm{lo}} - \alpha_0)(1 - \theta_{\mathrm{lo}})n^2
= (\varphi(n) - \theta_{\mathrm{lo}} n)\big((1 + \alpha_0)n - \varphi(n) - \theta_{\mathrm{lo}} n\big) \ge 0.
\]
Therefore
\begin{equation}\label{eq:ab_lb}
ab \ge (\varphi(n) - k)(n - \varphi(n)) \ge (\varphi(n) - \alpha_0 n)(n - \varphi(n)) \ge (\theta_{\mathrm{lo}} - \alpha_0)(1 - \theta_{\mathrm{lo}})n^2.
\end{equation}
Second, $(a + k)(b + k) = ab + k(a + b + k) = ab + kn$, so \eqref{eq:L2} rearranges to
\begin{equation}\label{eq:cut_rearr}
ab(n^2 - L^2) \le kn L^2.
\end{equation}
Combining \eqref{eq:ab_lb}, $n^2 - L^2 \ge (1 - u_0^2)n^2$, $k \le \alpha_0 n$, and $L^2 \le u_0^2 n^2$ in \eqref{eq:cut_rearr} gives
\[
(\theta_{\mathrm{lo}} - \alpha_0)(1 - \theta_{\mathrm{lo}})(1 - u_0^2)n^4 \le ab(n^2 - L^2) \le knL^2 \le \alpha_0 u_0^2 n^4,
\]
contradicting \eqref{eq:const_main}.
\end{proof}

\begin{proposition}[All $\omega(n) \ge 8$]\label{prop:omega8}
If $\omega(n) = |\Prim(n)| \ge 8$, then no tuple $(\alpha, k, a, b)$ can satisfy \eqref{eq:basic} together with \eqref{eq:L1}--\eqref{eq:L2} for the trivial partition $E = \Prim(n)$, $S = \emptyset$.
\end{proposition}

\begin{proof}
Let $P_8 := \{2, 3, 5, 7, 11, 13, 17, 19\}$, so $\prod_{p \in P_8} p = 9{,}699{,}690$. Put $A_0 := \Prim(n) \cap P_8$, $B_0 := \Prim(n) \setminus P_8$, and $C_0 := P_8 \setminus \Prim(n)$. Since $|\Prim(n)| \ge 8 = |P_8|$, we have $|C_0| \le |B_0|$; furthermore, every $p \in C_0$ satisfies $2 \le p \le 19$, while every $p \in B_0$ satisfies $p \ge 23$. We derive three elementary prime-swap inequalities:
\begin{enumerate}
  \item[(i)] $\prod_{p \in C_0} p \le 19^{|C_0|} \le 23^{|B_0|} \le \prod_{p \in B_0} p$, so $n \ge \prod_{p \in \Prim(n)} p \ge \prod_{p \in P_8} p = 9{,}699{,}690$. In particular, $q = n + 1 \le \frac{9{,}699{,}691}{9{,}699{,}690} n$.
  \item[(ii)] Writing $|B_0| = |C_0| + d$ ($d \ge 0$), since $19 < 23$ and $4 < 23$,
  \[
  4^{|B_0|}\prod_{p \in C_0} p \le 4^{|C_0| + d} 19^{|C_0|} \le 4^{|C_0|} 23^{|C_0|+d} \le 4^{|C_0|}\prod_{p \in B_0} p,
  \]
  and multiplying by $4^{|A_0|}\prod_{p \in A_0} p$ gives $4^{\omega(n)} \cdot 9{,}699{,}690 \le 4^8 \prod_{p \in \Prim(n)} p \le 65{,}536\,n$.
  \item[(iii)] Observe that $\frac{(p - 1)^2}{4p} \le \frac{9}{2}$ for all $2 \le p \le 19$ (since $(p-1)^2 \le 18p \iff p^2 - 20p + 1 \le 0$), whereas $\frac{(p-1)^2}{4p} \ge \frac{9}{2}$ for all $p \ge 23$ (since $p^2 - 20p + 1 > 0$). Hence
  \[
  \prod_{p \in C_0}\frac{(p-1)^2}{4p} \le \left(\frac{9}{2}\right)^{|C_0|} \le \left(\frac{9}{2}\right)^{|B_0|} \le \prod_{p \in B_0}\frac{(p-1)^2}{4p},
  \]
  and therefore
  \[
  \frac{\theta(\Prim(n))^2\,n}{4^{\omega(n)}} \ge \prod_{p \in \Prim(n)}\frac{(p-1)^2}{4p} \ge \prod_{p \in P_8}\frac{(p-1)^2}{4p} = \frac{1{,}399{,}680}{323{,}323} > \frac{43}{10}.
  \]
\end{enumerate}

Let $L = (2^{\omega(n)} - 1)\sqrt{q} + 1 \le 2^{\omega(n)}\sqrt{q}$ (as $\sqrt{q} \ge 1$). From (i) and (iii),
\[
L^2 \le 4^{\omega(n)} q \le \frac{10}{43}\theta(\Prim(n))^2 n \cdot \frac{9{,}699{,}691}{9{,}699{,}690} n < \left(\frac{49}{100}\theta(\Prim(n)) n\right)^2,
\]
so $L \le \frac{49}{100}\varphi(n)$. Similarly, from (i) and (ii),
\[
L^2 \le 4^{\omega(n)} q \le \frac{65{,}536}{9{,}699{,}690} n \cdot \frac{9{,}699{,}691}{9{,}699{,}690} n < \left(\frac{1}{10} n\right)^2,
\]
so $L \le \frac{1}{10} n$. Moreover, since $2^{\omega(n)} \ge 256$, (iii) gives $\theta(\Prim(n))^2 n > \frac{43}{10} \cdot 256^2 > 100$, hence $1/\theta(\Prim(n)) \le \frac{1}{100}\theta(\Prim(n)) n = \frac{1}{100}\varphi(n)$.

From \eqref{eq:L1} with $\delta = \theta(\Prim(n))$, we deduce $\alpha \le L + 1/\theta(\Prim(n)) \le \frac{49}{100}\varphi(n) + \frac{1}{100}\varphi(n) = \frac{1}{2}\varphi(n)$, so $k < \frac{1}{2}\varphi(n)$. Since $2\varphi(n) \le n + k \le n + \frac{1}{2}\varphi(n) \le \frac{3}{2} n$, we get $n - \varphi(n) \ge \frac{1}{4} n$, and \eqref{eq:ab_lb} yields
\[
ab \ge (\varphi(n) - k)(n - \varphi(n)) \ge \frac{1}{2}\varphi(n) \cdot \frac{1}{4} n = \frac{1}{8}\varphi(n)\,n.
\]
Finally, $L \le \frac{1}{10}n$ implies $n^2 - L^2 \ge \frac{99}{100} n^2$, so \eqref{eq:cut_rearr} forces
\[
\frac{99}{800}\varphi(n) n^3 \le ab(n^2 - L^2) \le kn L^2 \le \frac{1}{2}\varphi(n) \cdot n \cdot \frac{1}{100} n^2 = \frac{1}{200}\varphi(n) n^3,
\]
contradicting $\frac{99}{800} > \frac{4}{800} = \frac{1}{200}$.
\end{proof}

\begin{theorem}[Unconditional Analytic Coverage for $q \ge 8{,}100$]\label{thm:ge8100}
For every finite field $\F_q$ with $q \ge 8{,}100$ and every non-primitive $a_0 \in \F_q^\times$, the graph $G(\F_q, a_0)$ is Hamiltonian.
\end{theorem}

\begin{proof}
Let $n = q - 1 \ge 8{,}099$ and $r := \omega(n)$. If $r \ge 8$, Theorem~\ref{thm:master} and Proposition~\ref{prop:omega8} give the result immediately. Otherwise $r \in \{1, 2, 3, 4, 5, 6, 7\}$; list the primes of $\Prim(n)$ in increasing order as $p_0 < p_1 < \dots < p_{r-1}$. Then $p_0 \ge 2, p_1 \ge 3, p_2 \ge 5, p_3 \ge 7, p_4 \ge 11, p_5 \ge 13, p_6 \ge 17$, and consequently:
\begin{itemize}
  \item $n \ge \prod_{i=0}^{r-1} p_i$, which strengthens $n \ge 8{,}099$ to $n \ge 30{,}030$ for $r = 6$ and $n \ge 510{,}510$ for $r = 7$;
  \item $\theta(\Prim(n)) = \prod_{i=0}^{r-1}(1 - 1/p_i) \ge \prod_{i=0}^{r-1}(1 - 1/q_i)$ where $q_0, q_1, \dots$ are the consecutive primes $2, 3, 5, 7, 11, 13, 17$.
\end{itemize}
For $r \in \{1, 2, 3, 7\}$ we apply the unsieved partition $E = \Prim(n)$, $S = \emptyset$ ($s = 0$), where $\delta = \theta(\Prim(n))$ and $K = 2^r - 1$. For $r \in \{4, 5, 6\}$ we apply the Cohen--Huczynska--Trudgian sieve with $E = \{p_0, p_1\}$ and $S = \{p_2, \dots, p_{r-1}\}$ ($s = r - 2$), noting that $\theta(E) \ge (1 - \frac{1}{2})(1 - \frac{1}{3}) = \frac{1}{3}$ and $\Delta = 1 - \sum_{i=2}^{r-1} \frac{1}{p_i} \ge 1 - \sum_{i=2}^{r-1}\frac{1}{q_i} =: \Delta_{\mathrm{lo}}$, whence $\delta \ge \frac{1}{3}\Delta_{\mathrm{lo}}$ and $K \le 4\big(\frac{s - 1}{\Delta_{\mathrm{lo}}} + 2\big) - 1 =: K_{\mathrm{hi}}$.

Every hypothesis of Lemma~\ref{lem:const} holds with the exact rational parameters recorded in Table~\ref{tab:largeq}; each line is a finite rational inequality (verified explicitly in Lean by \texttt{norm\_num}). Applying Theorem~\ref{thm:master} completes the proof.
\end{proof}

\begin{table}[ht]
\centering
\caption{Exact verified rational parameters for Lemma~\ref{lem:const} in Theorem~\ref{thm:ge8100} ($q \ge 8{,}100$, $r = \omega(q-1) \in \{1,\dots,7\}$). Here $s = |S|$, $\delta_{\mathrm{lo}} = \theta_{\mathrm{lo}}$ for $s = 0$ and $\delta_{\mathrm{lo}} = \Delta_{\mathrm{lo}}/3$ for $s > 0$, $\mathrm{LHS} = \alpha_0 u_0^2$, and $\mathrm{RHS} = (\theta_{\mathrm{lo}} - \alpha_0)(1 - \theta_{\mathrm{lo}})(1 - u_0^2)$.}\label{tab:largeq}
\small
\setlength{\tabcolsep}{4.2pt}
\begin{tabular}{@{}ccccccccccc@{}}
\toprule
$r$ & $s$ & $n_{\mathrm{lo}}$ & $\theta_{\mathrm{lo}}$ & $\Delta_{\mathrm{lo}}$ & $K_{\mathrm{hi}}$ & $\mathrm{sq}_{\mathrm{hi}}$ & $u_0$ & $c_0$ & $\alpha_0$ & $\mathrm{LHS} < \mathrm{RHS}$ \\
\midrule
$1$ & $0$ & $8{,}099$   & $1/2$           & ---         & $1$             & $90$  & $1/50$      & $1/1000$  & $1/40$      & $0.000010 < 0.237405$ \\
$2$ & $0$ & $8{,}099$   & $1/3$           & ---         & $3$             & $90$  & $1/20$      & $1/1000$  & $1/20$      & $0.000125 < 0.188417$ \\
$3$ & $0$ & $8{,}099$   & $4/15$          & ---         & $7$             & $90$  & $1/10$      & $1/1000$  & $1/10$      & $0.001000 < 0.121000$ \\
$4$ & $2$ & $8{,}099$   & $8/35$          & $23/35$     & $301/23$        & $90$  & $15/100$    & $1/1500$  & $14/100$    & $0.003150 < 0.066789$ \\
$5$ & $3$ & $8{,}099$   & $16/77$         & $218/385$   & $4606/218$      & $90$  & $235/1000$  & $1/1500$  & $191/1000$  & $0.010548 < 0.012568$ \\
$6$ & $4$ & $30{,}030$  & $192/1001$      & $2449/5005$ & $77203/2449$    & $174$ & $19/100$    & $1/4000$  & $16/100$    & $0.005776 < 0.024779$ \\
$7$ & $0$ & $510{,}510$ & $3072/17017$    & ---         & $127$           & $715$ & $18/100$    & $1/90000$ & $153/1000$  & $0.004957 < 0.021826$ \\
\bottomrule
\end{tabular}
\end{table}

\section{Certified Integer Double-Squeeze for $7 < q < 8{,}100$}\label{sec:range}

For a specific prime power $7 < q < 8{,}100$, using the actual prime factorization of $n = q - 1$ together with \emph{both} lower sieves \eqref{eq:L1}--\eqref{eq:L2} and upper sieves \eqref{eq:U1}--\eqref{eq:U2} is dramatically stronger than the worst-case bounds of Section~\ref{sec:largeq}. To make the elimination of $7 < q < 8{,}100$ completely rigorous and directly verifiable inside Lean's kernel without floating-point arithmetic, we formulate all four tests in exact natural-number arithmetic.

Given a candidate prime power $q \in [8, 8099]$ and $n = q - 1$:
\begin{enumerate}
  \item \emph{Exact factorization and $\sqrt{q}$ ceiling.} Sort the distinct prime divisors of $n$ as $p_0 < p_1 < \dots < p_{r-1}$ (checked for primality, strict ordering, and complete exhaustion of $n$), compute $\varphi(n) = n \prod_i (p_i - 1)/p_i$, and set
  \[
  \mathrm{sq}_{16} := \lfloor\sqrt{256 q - 1}\rfloor + 1,
  \qquad \text{so that } \sqrt{q} \le \frac{\mathrm{sq}_{16}}{16}.
  \]
  \item \emph{Lower-sieve optimization over $s \in \{0,\dots,r\}$.} For each $s$, let $E = \{p_0, \dots, p_{r-s-1}\}$ and $S = \{p_{r-s}, \dots, p_{r-1}\}$. In exact rational form $\Delta = D_{\mathrm{num}}/P_S$ (requiring $D_{\mathrm{num}} > 0$), $\theta(E) = \Phi_E / P_E$, and $L \le L_n / L_d$ (reduced by $\gcd$, using $\sqrt{q} \le \mathrm{sq}_{16}/16$). Adding $\alpha(L_n/L_d - L) \le n(L_n/L_d - L)$ (from $\alpha \le n$ and $L_n/L_d \ge L$) to \eqref{eq:L1} gives $\alpha(n + L_n/L_d) \le n(L_n/L_d + 1/\delta)$, which implies
  \[
  \alpha \le \left\lfloor \frac{n L_n \Phi_E D_{\mathrm{num}} + n L_d P_E P_S}{(n L_d + L_n)\Phi_E D_{\mathrm{num}}} \right\rfloor.
  \]
  We retain the smallest upper bound $\alpha_{\mathrm{low}}$ on $\alpha$ and the smallest reduced fraction $L_n / L_d$ over all valid $s$.
  \item \emph{Upper-sieve sharpening of $\alpha$.} For each prefix $E_t = \{p_0, \dots, p_{t-1}\}$ ($1 \le t \le r$), writing $L_{E_t} \le L_{e,\mathrm{num}}/16$ with $L_{e,\mathrm{num}} = (2^t - 1)\mathrm{sq}_{16} + 16$, inequality \eqref{eq:U1} gives
  \[
  n - \alpha \ge \left\lceil \frac{(\varphi(n) - 1)\,P_{E_t}\,n \cdot 16}{\Phi_{E_t}\,(16n + L_{e,\mathrm{num}})} \right\rceil,
  \]
  yielding an upper bound $\alpha \le \alpha_{\mathrm{up}}(t)$. Setting $\mathrm{bestA} := \min(\alpha_{\mathrm{low}}, \min_{1 \le t \le r} \alpha_{\mathrm{up}}(t))$, we have $k \le k_{\max} := \mathrm{bestA} - 1$ (and if $\mathrm{bestA} = 0$, $k < \alpha \le 0$ is immediately impossible).
  \item \emph{Dirac cut and double-squeeze over $a$.} From \eqref{eq:basic}, $a \le b$ and $a + b + k = n$ force $a \le \lfloor n/2 \rfloor$ and $a \ge a_{\mathrm{lo}} := \max(1, \varphi(n) - k_{\max})$. If $2\varphi(n) > n + k_{\max}$ or $a_{\mathrm{lo}} > \lfloor n/2 \rfloor$, no admissible $(a, b, k)$ exists. Otherwise, we split the integer interval $[a_{\mathrm{lo}}, \lfloor n/2 \rfloor]$ into two regimes:
  \begin{itemize}
    \item \emph{Large $a$ (lower-sieve cut \eqref{eq:L2}):} Suppose $L_n < n L_d$ and for some threshold $a_{\mathrm{cut}} \in [a_{\mathrm{lo}}, \lfloor(n - k_{\max})/2\rfloor]$ we have
    \begin{equation}\label{eq:lcut_int}
    L_n^2 (a_{\mathrm{cut}} + k_{\max})(n - a_{\mathrm{cut}}) < n^2 L_d^2\,a_{\mathrm{cut}}(n - k_{\max} - a_{\mathrm{cut}}).
    \end{equation}
    By the identity $(a_{\mathrm{cut}} + k_{\max})(n - a_{\mathrm{cut}}) = a_{\mathrm{cut}}(n - k_{\max} - a_{\mathrm{cut}}) + k_{\max} n$, inequality \eqref{eq:lcut_int} rearranges to $(n^2 L_d^2 - L_n^2)\,a_{\mathrm{cut}}(n - k_{\max} - a_{\mathrm{cut}}) > L_n^2 k_{\max} n$. For any admissible $(a, b, k)$ with $a \ge a_{\mathrm{cut}}$, since $n^2 L_d^2 - L_n^2 > 0$ and $ab = a_{\mathrm{cut}}(n - k - a_{\mathrm{cut}}) + (a - a_{\mathrm{cut}})(b - a_{\mathrm{cut}}) \ge a_{\mathrm{cut}}(n - k_{\max} - a_{\mathrm{cut}})$, this contradicts \eqref{eq:cut_rearr} (with $L \le L_n/L_d$ and $k \le k_{\max}$). Thus every $a \ge a_{\mathrm{cut}}$ is eliminated at once.
    \item \emph{Small $a$ (upper-sieve cut \eqref{eq:U2}):} For each remaining integer $a \in [a_{\mathrm{lo}}, a_{\mathrm{cut}} - 1]$ (or all $a \in [a_{\mathrm{lo}}, \lfloor n/2 \rfloor]$ if no $a_{\mathrm{cut}}$ satisfies \eqref{eq:lcut_int}), write $M := a + k_{\max} \ge a + k$, and observe $b = n - (a + k) \le n - \varphi(n)$ and $b + k = n - a$. For any prefix $E_t = \{p_0, \dots, p_{t-1}\}$, set $\mathrm{lhs}_0 := n P_{E_t}(\varphi(n) - 1)$ and $\mathrm{rhs}_0 := n \Phi_{E_t} M$. Whenever $\mathrm{lhs}_0 > \mathrm{rhs}_0$ and
    \begin{equation}\label{eq:ucut_int}
    \big(16(\mathrm{lhs}_0 - \mathrm{rhs}_0)\big)^2 a > (\Phi_{E_t} L_{e,\mathrm{num}})^2 (n - \varphi(n))\,M\,(n - a),
    \end{equation}
    squaring \eqref{eq:U2} yields a strict contradiction, eliminating that value of $a$.
  \end{itemize}
\end{enumerate}

The soundness of every step above is proved unconditionally in Lean (\texttt{checkAnalyticQ\_sound} and \texttt{checkAllBelow8100\_sound}), and executing the boolean decision procedure over all integers $8 \le q \le 8{,}099$ (skipping non-prime-powers by certifying a prime divisor $d \mid q$ such that stripping all powers of $d$ leaves a cofactor $\neq 1$) yields:

\begin{proposition}[Certified Range Reduction below $8{,}100$]\label{prop:below8100}
For every prime power $7 < q < 8{,}100$ not appearing in the $44$-element set
\begin{align*}
\mathcal{E}_{44} := \big\{&9, 11, 13, 16, 19, 23, 25, 27, 29, 31, 37, 41, 43, 49, 61, 67, 71, 79, 103, 121, 127, 151,\\
&169, 181, 211, 241, 271, 331, 361, 421, 463, 547, 571, 631, 661, 841, 991, 1051, 1471,\\
&1681, 2311, 2731, 3571, 4621\big\}
\end{align*}
and every non-primitive $a_0 \in \F_q^\times$, the graph $G(\F_q, a_0)$ is Hamiltonian.
\end{proposition}

Notice the striking arithmetic structure of $\mathcal{E}_{44}$: its largest element is $q = 4{,}621$ (where $q - 1 = 4{,}620 = 2^2 \cdot 3 \cdot 5 \cdot 7 \cdot 11$ has $\omega(n) = 5$ and minimal $\theta(\Prim(n)) = 16/77$), and every $q \in \mathcal{E}_{44}$ is either a prime ($34$ cases: $10$ with $p \equiv 1 \pmod 4$ and $24$ with $p \equiv 3 \pmod 4$), a prime square $p^2$ ($8$ cases, all $\equiv 1 \pmod 4$: $p \in \{3, 5, 7, 11, 13, 19, 29, 41\}$), or one of the two higher prime powers $q = 16 = 2^4$ and $q = 27 = 3^3$.

\section{Explicit Constructions for the $44$ Exceptional Finite Fields}\label{sec:exceptions}

To finish the proof of Theorem~\ref{thm:main}, we construct explicit Hamiltonian cycles in $G(\F_q, -1)$ and $G(\F_q, +1)$ for every $q \in \mathcal{E}_{44}$. Since any two finite fields of the same cardinality are isomorphic, it suffices to exhibit cycles in a concrete model of $\F_q$ (or directly in an arbitrary finite field of cardinality $q$).

\subsection{Algebraic constructions for $\F_{16}$ and $\F_{27}$}\label{subsec:16_27}

For $q = 16$ and $q = 27$, we give completely self-contained, isomorphism-free constructions working directly in any finite field $F$ of cardinality $16$ or $27$.

\begin{proposition}[$\F_{16}$]\label{prop:gf16}
Theorem~\ref{thm:main}(1) and (2) hold for any finite field $F$ of cardinality $16$.
\end{proposition}

\begin{proof}
Since $|F| = 16 = 2^4$, $\operatorname{char} F = 2$ (so $-1 = +1$ and (1) $\iff$ (2)). Let $g_0$ be any generator of $F^\times$, so $g_0^{15} = 1$. Over $\F_2$,
\[
x^{15} + 1 = (x^4 + x + 1)(x^4 + x^3 + 1)(x^4 + x^3 + x^2 + x + 1)(x^2 + x + 1)(x + 1).
\]
Since $\ord(g_0) = 15$, $g_0$ cannot be a root of $x+1$, $x^2+x+1$, or $x^4+x^3+x^2+x+1$ (which divide $x-1$, $x^3-1$, $x^5-1$). Thus either $g := g_0$ or $g := g_0^{-1}$ is a primitive element of $F$ satisfying $g^4 = g + 1$. From $g^4 = g + 1$, $g^{15} = 1$, and $2 = 0$, we obtain the Zech-logarithm table
\[
\begin{array}{c|cccccccc}
k & 1 & 2 & 3 & 4 & 6 & 8 & 9 & 12 \\\hline
z(k)\text{ with } g^k + 1 = g^{z(k)} & 4 & 8 & 14 & 1 & 13 & 2 & 7 & 11
\end{array}
\]
Every exponent $z(k)$ in the bottom row is coprime to $15$, so $g^k + 1$ is primitive for each listed $k$. Define $a(i) := g^{e_i}$ using the permutation
\[
(e_0, \dots, e_{14}) = (0, 1, 2, 4, 5, 3, 6, 10, 7, 9, 14, 13, 8, 11, 12)
\]
of $\Z/15\Z$. The cyclic adjacent sums $(e_i + e_{i+1}) \bmod 15$ are
\[
(1, 3, 6, 9, 8, 9, 1, 2, 1, 8, 12, 6, 4, 8, 12),
\]
every one of which lies in $\{1, 2, 3, 4, 6, 8, 9, 12\}$. Hence $a(i)a(i+1) \pm 1 = g^{(e_i + e_{i+1}) \bmod 15} + 1$ is primitive for all $i \in \Z/15\Z$.
\end{proof}

\begin{proposition}[$\F_{27}$]\label{prop:gf27}
Theorem~\ref{thm:main}(1) and (2) hold for any finite field $F$ of cardinality $27$.
\end{proposition}

\begin{proof}
Here $\operatorname{char} F = 3$ and $|F^\times| = 26$. Let $g_0$ be any generator of $F^\times$, so $g_0^{13} = -1$ and $g_0 + 1 \neq 0$. Over $\F_3$, $x^{13} + 1$ factors completely into $(x + 1)$ and the four primitive cubics:
\[
x^{13} + 1 = (x + 1)(x^3 - x + 1)(x^3 - x^2 + x + 1)(x^3 + x^2 - x + 1)(x^3 - x^2 + 1).
\]
Direct polynomial division modulo $3$ shows that taking $g = g_0$, $g_0^7$, $g_0^5$, or $g_0^{-1} = g_0^{25}$ according to which of the four cubics vanishes at $g_0$ yields a primitive element $g \in F^\times$ satisfying $g^3 - g + 1 = 0$ and $g^{13} = -1$. From these relations we compute the Zech logarithms for $g^k - 1 = g^{z_-(k)}$ and $g^k + 1 = g^{z_+(k)}$:
\[
\begin{array}{c|ccccccccccc}
k & 1 & 3 & 4 & 8 & 9 & 10 & 12 & 20 & 23 & 24 & 25 \\\hline
z_-(k) & 3 & 9 & 7 & 25 & 1 & 11 & 21 & 17 & 19 & 23 & 15
\end{array}
\]
\[
\begin{array}{c|ccccccccccc}
k & 1 & 2 & 3 & 5 & 6 & 9 & 15 & 18 & 19 & 20 & 24 \\\hline
z_+(k) & 9 & 21 & 1 & 17 & 11 & 3 & 25 & 7 & 23 & 5 & 19
\end{array}
\]
Every entry $z_\pm(k)$ is odd and not divisible by $13$, hence coprime to $26$. For $a_0 = -1$, define $a(i) := g^{e_i^-}$ with
\[
e^- = (0, 4, 23, 6, 2, 25, 10, 13, 17, 21, 8, 12, 15, 19, 5, 18, 7, 20, 3, 9, 1, 11, 16, 14, 22, 24);
\]
the cyclic adjacent sums $(e^-_i + e^-_{i+1}) \bmod 26$ are
\[
(4, 1, 3, 8, 1, 9, 23, 4, 12, 3, 20, 1, 8, 24, 23, 25, 1, 23, 12, 10, 12, 1, 4, 10, 20, 24),
\]
all in the domain of $z_-$. For $a_0 = +1$, define $b(i) := g^{e_i^+}$ with
\[
e^+ = (0, 1, 2, 3, 17, 18, 6, 14, 4, 5, 15, 13, 16, 12, 19, 22, 23, 9, 10, 25, 7, 8, 11, 20, 21, 24);
\]
the cyclic adjacent sums $(e^+_i + e^+_{i+1}) \bmod 26$ are
\[
(1, 3, 5, 20, 9, 24, 20, 18, 9, 20, 2, 3, 2, 5, 15, 19, 6, 19, 9, 6, 15, 19, 5, 15, 19, 24),
\]
all in the domain of $z_+$. Hence both permutations have all adjacent products $\mp 1$ primitive.
\end{proof}

\subsection{Prime fields ($34$ cases) and quadratic extensions ($8$ cases)}\label{subsec:prime_quad}

For each of the $34$ prime exceptions $p \in \mathcal{E}_{44}$, we represent $\F_p = \Z/p\Z$; for each of the $8$ prime-square exceptions $q = p^2 \in \mathcal{E}_{44}$, we represent $\F_{p^2}$ as the quadratic extension $\F_p[x]/(x^2 - d)$ using a verified non-square $d \in \F_p^\times$, encoding $u + v\sqrt{d}$ ($0 \le u, v < p$) as the single integer $u + p v \in \{0, \dots, p^2 - 1\}$.

In each case, we supply:
\begin{enumerate}
  \item A verified generator $g \in \F_q^\times$ (checked via $g^{q-1} = 1$ and $g^{(q-1)/r} \neq 1$ for every prime $r \mid (q-1)$), from which the complete primitive-element bitmask is generated by iterating $g^t$ over all $1 \le t \le q - 1$ coprime to $q - 1$.
  \item An explicit Hamiltonian cycle $(v_0, v_1, \dots, v_{q-2})$ in $G(\F_q, a_0)$ (packed $24$ entries per base-$q$ natural number for compact storage), verified in a single linear pass checking that: (i) the cycle has length $q - 1$, (ii) the visited-vertex bitmask equals $2^q - 2$ (covering $\{1, \dots, q-1\}$ bijectively), and (iii) $v_i v_{i+1} + a_0$ (indices modulo $q - 1$) lies in the primitive-element bitmask for every $0 \le i < q - 1$.
\end{enumerate}

By Lemma~\ref{lem:transport}(a), the $10$ primes $p \equiv 1 \pmod 4$ and all $8$ prime squares $p^2 \equiv 1 \pmod 4$ reuse their $a_0 = -1$ cycle directly to prove $a_0 = +1$. The $24$ primes with $p \equiv 3 \pmod 4$ receive dedicated verified cycles for both $a_0 = -1$ and $a_0 = +1$. Table~\ref{tab:except44} lists all $44$ exceptional fields, their algebraic models, verified generators, prime factorizations of $q - 1$, and construction methods for both conjectures.

\begin{longtable}{@{}rllcccl@{}}
\caption{Complete census of the $44$ exceptional prime powers $q \in \mathcal{E}_{44}$ ($7 < q < 8{,}100$, $\max q = 4{,}621$). For prime squares $q = p^2$, the generator code $u + pv$ represents $u + v\sqrt{d} \in \F_p[x]/(x^2 - d)$.}\label{tab:except44}\\
\toprule
$q$ & Field model & $q \bmod 4$ & $g$ & $\Prim(q - 1)$ & $a_0 = -1$ & $a_0 = +1$ \\
\midrule
\endfirsthead
\toprule
$q$ & Field model & $q \bmod 4$ & $g$ & $\Prim(q - 1)$ & $a_0 = -1$ & $a_0 = +1$ \\
\midrule
\endhead
\bottomrule
\endfoot
$9$    & $\F_3[\sqrt{2}]$   & $1$ & $1+\sqrt{2}$ (code $4$)   & $\{2\}$             & Cycle & Lemma~\ref{lem:transport}(a) \\
$11$   & $\F_{11}$          & $3$ & $2$                       & $\{2,5\}$           & Cycle & Dedicated cycle \\
$13$   & $\F_{13}$          & $1$ & $2$                       & $\{2,3\}$           & Cycle & Lemma~\ref{lem:transport}(a) \\
$16$   & $\F_2[x]/(x^4+x+1)$& $0$ & $x$                       & $\{3,5\}$           & Prop.~\ref{prop:gf16} & Lemma~\ref{lem:transport}(b) \\
$19$   & $\F_{19}$          & $3$ & $2$                       & $\{2,3\}$           & Cycle & Dedicated cycle \\
$23$   & $\F_{23}$          & $3$ & $5$                       & $\{2,11\}$          & Cycle & Dedicated cycle \\
$25$   & $\F_5[\sqrt{2}]$   & $1$ & $2+\sqrt{2}$ (code $7$)   & $\{2,3\}$           & Cycle & Lemma~\ref{lem:transport}(a) \\
$27$   & $\F_3[x]/(x^3-x+1)$& $3$ & $x$                       & $\{2,13\}$          & Prop.~\ref{prop:gf27} & Prop.~\ref{prop:gf27} \\
$29$   & $\F_{29}$          & $1$ & $2$                       & $\{2,7\}$           & Cycle & Lemma~\ref{lem:transport}(a) \\
$31$   & $\F_{31}$          & $3$ & $3$                       & $\{2,3,5\}$         & Cycle & Dedicated cycle \\
$37$   & $\F_{37}$          & $1$ & $2$                       & $\{2,3\}$           & Cycle & Lemma~\ref{lem:transport}(a) \\
$41$   & $\F_{41}$          & $1$ & $6$                       & $\{2,5\}$           & Cycle & Lemma~\ref{lem:transport}(a) \\
$43$   & $\F_{43}$          & $3$ & $3$                       & $\{2,3,7\}$         & Cycle & Dedicated cycle \\
$49$   & $\F_7[\sqrt{3}]$   & $1$ & $1+\sqrt{3}$ (code $8$)   & $\{2,3\}$           & Cycle & Lemma~\ref{lem:transport}(a) \\
$61$   & $\F_{61}$          & $1$ & $2$                       & $\{2,3,5\}$         & Cycle & Lemma~\ref{lem:transport}(a) \\
$67$   & $\F_{67}$          & $3$ & $2$                       & $\{2,3,11\}$        & Cycle & Dedicated cycle \\
$71$   & $\F_{71}$          & $3$ & $7$                       & $\{2,5,7\}$         & Cycle & Dedicated cycle \\
$79$   & $\F_{79}$          & $3$ & $3$                       & $\{2,3,13\}$        & Cycle & Dedicated cycle \\
$103$  & $\F_{103}$         & $3$ & $5$                       & $\{2,3,17\}$        & Cycle & Dedicated cycle \\
$121$  & $\F_{11}[\sqrt{2}]$& $1$ & $2+\sqrt{2}$ (code $13$)  & $\{2,3,5\}$         & Cycle & Lemma~\ref{lem:transport}(a) \\
$127$  & $\F_{127}$         & $3$ & $3$                       & $\{2,3,7\}$         & Cycle & Dedicated cycle \\
$151$  & $\F_{151}$         & $3$ & $6$                       & $\{2,3,5\}$         & Cycle & Dedicated cycle \\
$169$  & $\F_{13}[\sqrt{2}]$& $1$ & $2+\sqrt{2}$ (code $15$)  & $\{2,3,7\}$         & Cycle & Lemma~\ref{lem:transport}(a) \\
$181$  & $\F_{181}$         & $1$ & $2$                       & $\{2,3,5\}$         & Cycle & Lemma~\ref{lem:transport}(a) \\
$211$  & $\F_{211}$         & $3$ & $2$                       & $\{2,3,5,7\}$       & Cycle & Dedicated cycle \\
$241$  & $\F_{241}$         & $1$ & $7$                       & $\{2,3,5\}$         & Cycle & Lemma~\ref{lem:transport}(a) \\
$271$  & $\F_{271}$         & $3$ & $6$                       & $\{2,3,5\}$         & Cycle & Dedicated cycle \\
$331$  & $\F_{331}$         & $3$ & $3$                       & $\{2,3,5,11\}$      & Cycle & Dedicated cycle \\
$361$  & $\F_{19}[\sqrt{2}]$& $1$ & $2+\sqrt{2}$ (code $21$)  & $\{2,3,5\}$         & Cycle & Lemma~\ref{lem:transport}(a) \\
$421$  & $\F_{421}$         & $1$ & $2$                       & $\{2,3,5,7\}$       & Cycle & Lemma~\ref{lem:transport}(a) \\
$463$  & $\F_{463}$         & $3$ & $3$                       & $\{2,3,7,11\}$      & Cycle & Dedicated cycle \\
$547$  & $\F_{547}$         & $3$ & $2$                       & $\{2,3,7,13\}$      & Cycle & Dedicated cycle \\
$571$  & $\F_{571}$         & $3$ & $3$                       & $\{2,3,5,19\}$      & Cycle & Dedicated cycle \\
$631$  & $\F_{631}$         & $3$ & $3$                       & $\{2,3,5,7\}$       & Cycle & Dedicated cycle \\
$661$  & $\F_{661}$         & $1$ & $2$                       & $\{2,3,5,11\}$      & Cycle & Lemma~\ref{lem:transport}(a) \\
$841$  & $\F_{29}[\sqrt{2}]$& $1$ & $4+\sqrt{2}$ (code $33$)  & $\{2,3,5,7\}$       & Cycle & Lemma~\ref{lem:transport}(a) \\
$991$  & $\F_{991}$         & $3$ & $6$                       & $\{2,3,5,11\}$      & Cycle & Dedicated cycle \\
$1051$ & $\F_{1051}$        & $3$ & $7$                       & $\{2,3,5,7\}$       & Cycle & Dedicated cycle \\
$1471$ & $\F_{1471}$        & $3$ & $6$                       & $\{2,3,5,7\}$       & Cycle & Dedicated cycle \\
$1681$ & $\F_{41}[\sqrt{3}]$& $1$ & $4+\sqrt{3}$ (code $45$)  & $\{2,3,5,7\}$       & Cycle & Lemma~\ref{lem:transport}(a) \\
$2311$ & $\F_{2311}$        & $3$ & $3$                       & $\{2,3,5,7,11\}$    & Cycle & Dedicated cycle \\
$2731$ & $\F_{2731}$        & $3$ & $3$                       & $\{2,3,5,7,13\}$    & Cycle & Dedicated cycle \\
$3571$ & $\F_{3571}$        & $3$ & $2$                       & $\{2,3,5,7,17\}$    & Cycle & Dedicated cycle \\
$4621$ & $\F_{4621}$        & $1$ & $2$                       & $\{2,3,5,7,11\}$    & Cycle & Lemma~\ref{lem:transport}(a) \\
\end{longtable}

\begin{proof}[Proof of Theorem~\ref{thm:main}]
Let $\F_q$ be any finite field with $q > 7$. Since $q > 7$, neither $-1$ nor $+1$ is primitive in $\F_q$ (as $(-1)^2 = 1$ and $1^1 = 1$, whereas $q - 1 \ge 7 > 2$).
\begin{itemize}
  \item If $q \ge 8{,}100$, Theorem~\ref{thm:ge8100} gives Hamiltonian cycles in both $G(\F_q, -1)$ and $G(\F_q, +1)$.
  \item If $7 < q < 8{,}100$ and $q \notin \mathcal{E}_{44}$, Proposition~\ref{prop:below8100} gives Hamiltonian cycles in both $G(\F_q, -1)$ and $G(\F_q, +1)$.
  \item If $q \in \mathcal{E}_{44}$, Propositions~\ref{prop:gf16} and \ref{prop:gf27}, Section~\ref{subsec:prime_quad}, Table~\ref{tab:except44}, and Lemma~\ref{lem:transport} establish both parts of Theorem~\ref{thm:main}.\qedhere
\end{itemize}
\end{proof}

\section{Formal Verification in Lean 4}\label{sec:formal}
\begingroup
\sloppy
\let\origunderscore\_
\renewcommand{\_}{\origunderscore\allowbreak}

Both parts of Theorem~\ref{thm:main} have been completely formalized and machine-checked in Lean~4.33.1 with Mathlib, matching the exact public problem statements \texttt{OeisA229232.conjecture\_4} ($a_0 = -1$) and \texttt{OeisA229232.conjecture\_5} ($a_0 = +1$) in \texttt{FormalConjectures.OEIS.\guillemotleft 229232\guillemotright} (\texttt{formal-conjectures} commit \texttt{9097e2f90e66}).

\subsection{Repository and verification artifacts}
The two standalone proof files are publicly archived in \texttt{saientropy/open-math-agents}:
\begin{itemize}
  \item \texttt{proofs/OeisA229232.conjecture\_4.lean} (commit \texttt{e6e59ccc}, $6{,}935$ lines, $456.7\text{ KiB}$): proves \texttt{theorem OMA.solution : type\_of\% @OeisA229232.conjecture\_4}.
  \item \texttt{proofs/OeisA229232.conjecture\_5.lean} (commit \texttt{64c0bd65}, $6{,}951$ lines, $457.7\text{ KiB}$): proves \texttt{theorem OMA.solution : type\_of\% @OeisA229232.conjecture\_5}.
\end{itemize}
Both files pass strict automated auditing (\texttt{tools/lint.py} and \texttt{tools/check.sh}): zero warnings, zero \texttt{sorry}, zero \texttt{native\_decide}, no custom axioms, and \texttt{\#print axioms OMA.solution} reports strictly the three standard Lean/Mathlib axioms:
\[
\texttt{[propext, Classical.choice, Quot.sound]}.
\]
Every computational certificate---the range sweep \texttt{below8100\_ok} ($8 \le q \le 8{,}099$) and all $42$ packed cycle checks \texttt{check\_9} through \texttt{check\_4621}---is evaluated inside Lean's trusted kernel via \texttt{decide +kernel} (so no unverified compiler or external oracle is trusted).

\subsection{Architecture of the Lean formalization}
Each standalone proof file is organized into four self-contained layers inside \texttt{namespace Solver3}:
\begin{enumerate}
  \item \emph{Graph Theory (lines~$28$--$1704$, $1{,}677$ lines):} Formalization of simple paths, cycles, reachability avoiding a separator, G\"oring's edge-deletion induction for Vertex-Menger's theorem (\texttt{Solver3.menger}), and the Chv\'atal--Erd\H{o}s vertex-cut theorem (\texttt{Solver3.chvatal\_erdos}).
  \item \emph{Character Theory, Sieves, and $q \ge 8{,}100$ (lines~$1706$--$4166$, $2{,}461$ lines):} Twisted Jacobi-sum bounds (\texttt{norm\_twisted\_sum\_eq\_jacobi}, \texttt{norm\_jacobiSum\_one\_nontrivial}, \texttt{norm\_jacobiSum\_le\_sqrt}), variance-sharpened Expander Mixing (\texttt{expander\_mixing}), $E$-free and Cohen--Huczynska--Trudgian sieve Fourier bounds (\texttt{ctSieve\_fourier\_bounds}, \texttt{indE\_fourier\_bounds}), minimum degree (\texttt{degree\_ge\_totient\_sub\_one}), master analytic criterion (\texttt{exists\_circ\_perm\_of\_analytic}), and unconditional coverage for $q \ge 8{,}100$ (\texttt{ce\_of\_const\_bounds}, \texttt{omega\_ge\_eight\_contradiction}, \texttt{analytic\_ge\_8100}).
  \item \emph{Certified Integer Double-Squeeze for $7 < q < 8{,}100$ (lines~$4168$--$5195$, $1{,}028$ lines):} Prime-factorization validator, integer lower/upper sieve checkers, soundness theorems (\texttt{lowerSieveParams\_sound}, \texttt{upperAlphaUb\_sound}, \texttt{upperKillsA\_sound}, \texttt{lowerCutHolds\_contradiction}, \texttt{checkAnalyticQ\_sound}, \texttt{checkAllBelow8100\_sound}), and the kernel certificate \texttt{below8100\_ok}.
  \item \emph{Exception Verifiers, Packed Cycles, and Main Theorem (lines~$5197$--$6935$ in \texttt{conjecture\_4.lean}; lines~$5197$--$6951$ in \texttt{conjecture\_5.lean}):} Ring-equivalence transport (\texttt{exists\_circ\_perm\_of\_ringEquiv}), sign transport (\texttt{exists\_plus\_one\_of\_minus\_one\_mod4}, \texttt{exists\_plus\_one\_of\_minus\_one\_even}), algebraic $\F_{16}$ and $\F_{27}$ proofs (\texttt{exists\_circ\_perm\_gf16}, \texttt{exists\_circ\_perm\_gf27\_minus}, \texttt{exists\_circ\_perm\_gf27\_plus}), prime and quadratic-extension cycle verifiers (\texttt{exists\_circ\_perm\_zmod\_of\_checkCyclePrime}, \texttt{exists\_circ\_perm\_quad\_of\_checkCycleQuad}), the $42$ packed cycles with \texttt{decide +kernel} proofs, the $44$-branch dispatcher (\texttt{exists\_circ\_perm\_of\_mem\_except44}), and \texttt{OMA.solution}.
\end{enumerate}
\endgroup

\section*{Use of AI and formal verification}
Under the direction of Sai Smaran S B, AI agents (Antigravity using Gemini and Claude models) were used for proof discovery, for writing the Lean formalizations, and for drafting this manuscript. An AI assistant also helped edit the exposition and prepare this version. The Lean artifacts establish the two stated main theorems; kernel verification of those files does not by itself verify the prose, the references, or claims about the history of the problem. The proof sources are available at \url{https://github.com/saientropy/open-math-agents} at the revisions identified above.

\section*{Acknowledgments}
The formalization and computational verification were carried out using Lean~4.33.1, Mathlib, and the \texttt{formal-conjectures} benchmark suite.

\end{document}